\documentclass[10pt, reqno]{amsart}
\usepackage[margin=1.3in]{geometry}
\usepackage{amsmath,amssymb,amsthm,mathrsfs,enumerate,bm,xcolor,multirow,pbox}
\usepackage{mathrsfs}
\usepackage{algorithm,algorithmic,float}
\usepackage{graphicx,color,framed,tikz,caption,subcaption}
\usepackage{enumitem}
\setlist{leftmargin=9mm}
\usepackage[colorlinks,linkcolor=black,citecolor=black,urlcolor=black]{hyperref}
\allowdisplaybreaks[4]
\numberwithin{equation}{section}
\newcommand{\N}{\mathbb{N}}
\newcommand{\R}{\mathbb{R}}

\newcommand{\G}{\mathbb{G}}

\newcommand{\pnorm}[2]{\lVert #1\rVert_{#2}}
\newcommand{\bigpnorm}[2]{\big\lVert#1\big\rVert_{#2}}
\newcommand{\biggpnorm}[2]{\bigg\lVert#1\bigg\rVert_{#2}}
\newcommand{\abs}[1]{\lvert#1\rvert}

\newcommand{\biggabs}[1]{\bigg\lvert#1\bigg\rvert}

\renewcommand{\epsilon}{\varepsilon}

\renewcommand{\d}[1]{\mathrm{d}#1}

\newcommand{\floor}[1]{\lfloor #1 \rfloor}

\newcommand{\smallop}{\mathfrak{o}_{\mathbf{P}}}

\newcommand{\bigop}{\mathcal{O}_{\mathbf{P}}}

\newcommand{\smallo}{\mathfrak{o}}
\newcommand{\bigo}{\mathcal{O}}

\DeclareMathOperator{\E}{\mathbb{E}}
\DeclareMathOperator{\Prob}{\mathbb{P}}

\DeclareMathOperator{\var}{Var}

\let\liminf\relax
\DeclareMathOperator*\liminf{\underline{lim}}
\let\limsup\relax
\DeclareMathOperator*\limsup{\overline{lim}}

\newcommand{\beq}{\begin{equation}}
\newcommand{\eeq}{\end{equation}}
\newcommand{\beqa}{\begin{equation} \begin{aligned}}
\newcommand{\eeqa}{\end{aligned} \end{equation}}
\newcommand{\beqas}{\begin{equation*} \begin{aligned}}
\newcommand{\eeqas}{\end{aligned} \end{equation*}}

\newcommand{\bit}{\begin{itemize}}
	\newcommand{\eit}{\end{itemize}}
\newcommand{\bmat}{\begin{bmatrix}}
	\newcommand{\emat}{\end{bmatrix}}

\theoremstyle{definition}\newtheorem{problem}{Problem}[section]
\theoremstyle{definition}\newtheorem{definition}[problem]{Definition}
\theoremstyle{definition}
\theoremstyle{remark}

\theoremstyle{remark}
\theoremstyle{definition}\newtheorem{example}[problem]{Example}
\theoremstyle{plain}\newtheorem{theorem}[problem]{Theorem}
\theoremstyle{plain}
\theoremstyle{plain}\newtheorem{lemma}[problem]{Lemma}
\theoremstyle{plain}\newtheorem{proposition}[problem]{Proposition}
\theoremstyle{plain}\newtheorem{corollary}[problem]{Corollary}
\theoremstyle{plain}

\AtBeginDocument{%
	\def\MR#1{}
}

\begin{document}

\title[Corrections]{Corrections to ``Complex sampling designs: uniform limit theorems and applications''}
\author[Q. Han]{Qiyang Han}

\address[Q. Han]{
	Department of Statistics, Rutgers University, Piscataway, NJ 08854, USA.
}
\email{qh85@stat.rutgers.edu}

\date{\today}

\begin{abstract}
In this note, we provide a set of strengthened assumptions on the complex design variables to ensure the validity of the abstract uniform limit theorems in \cite{han2021complex}. The strengthened conditions are formulated in terms of the Azadkia--Chatterjee coefficient of conditional dependence for the design variables, are easily verified for all complex designs considered in \cite{han2021complex}, and are shown to be generically tight.
\end{abstract}

\maketitle

It was brought to our attention that \cite{popov2026comment} had identified an insufficiency in the assumptions (A2-LLN) and (A2-CLT) (to be detailed below) for the uniform limit theorems for Horvitz--Thompson empirical processes in \cite{han2021complex}. \cite{popov2026comment} further suggested a `uniform subgaussian condition' for the design variables as an alternative sufficient condition. This condition does not distinguish between the different scales needed for a Glivenko-Cantelli theorem (uniform LLN) and a Donsker theorem (uniform CLT), fails to hold for certain important classes of complex designs in \cite{han2021complex} (such as high entropy designs), and leads to a conceptually involved proof that relies substantially on major external results.

The purpose of this note is to provide a set of natural, strengthened assumptions (A2-LLN)' and (A2-CLT)', formulated in terms of the Azadkia-Chatterjee coefficient of conditional dependence for the design variables \cite{azadkia2021simple}, to ensure the validity of these uniform limit theorems. The strengthened assumptions are easily verified for all the examples of complex designs in \cite{han2021complex} and are further shown to be tight in a certain sense. The proof presented here is short, elementary, and self-contained.

\section{Setup and corrections}\label{sec:main}
\subsection{Setup}
We follow the setup of
\cite[Section~2.1]{han2021complex}:
\begin{itemize}
	\item Let $(Y_i,Z_i)_{i=1}^N$ be i.i.d., let $P$ be the marginal law of $Y_i$,
	and write $U_N=\{1,\ldots,N\}$.
	\item The design variables $\xi^{(N)}=(\xi_i)_{i\le N}$
	take values in $[0,1]^N$ and satisfy
	$\xi^{(N)}\perp Y^{(N)}\mid Z^{(N)}$. For a sample $s\subset U_N$,
	the usual choice is $\xi_i=\bm1_{\{i\in s\}}$. 
\end{itemize}
We also need some notation:
\begin{itemize}
	\item Let $\pi_i=\E[\xi_i\mid Z^{(N)}]$.
	\item Let $\Prob_d,\E_d$ denote probability and expectation conditional on the observations $Z^{(N)}$.
	\item Let $
	\Prob_N^\pi =N^{-1}\sum_{i=1}^N ({\xi_i}/{\pi_i})\delta_{Y_i}$ and 
	$\Prob_N = N^{-1} \sum_{i=1}^N \delta_{Y_i}$ be the empirical measures,
	and let $\G_N^\pi=\sqrt N(\Prob_N^\pi-P)$ and $\G_N=\sqrt N(\Prob_N-P)$ be the associated empirical processes. 
	\item Let $w_N\equiv N^{-1}\abs{\sum_i(\xi_i/\pi_i-1)}$.
	\item We write $\|H\|_{\mathcal F}=\sup_{f\in\mathcal F}|Hf|$ for a countable class
	$\mathcal F$ of measurable functions. 
\end{itemize}
The assumptions imposed in \cite{han2021complex} on the complex designs are as follows:
\begin{enumerate}[align=left, leftmargin=6em, labelwidth=5em, labelsep=1em]
	\item[(A1)] $\min_{i\le N}\pi_i\ge\pi_0$ a.s. for some $\pi_0>0$.
	\item[(A2-LLN)] $w_N=\smallop(1)$.
	\item[(A2-CLT)] $\sqrt{N} w_N=\bigop(1)$.
\end{enumerate}

\subsection{Definition of $v_N$}

\begin{definition}
	Draw a uniform permutation of $U_N$ independent of all other variables, and let $J$ be the set of its first $m=\lfloor N/2\rfloor$
	labels and let $I$ be the next label. Set $\xi_J=(\xi_j)_{j\in J}$ and $q_{I,J}=\E[\xi_I\mid Z^{(N)},I,J,\xi_J]$, and define $v_N\geq 0$ by 
	\begin{align}\label{eq:vn}
	v_N^2 &\equiv \E[(q_{I,J}-\pi_I)^2\mid Z^{(N)}]=\frac{1}{\binom{N}{m}(N-m)}\sum_{\substack{A \subset U_N:\abs{A}=m}}\sum_{i \notin A} \E_d \big(\E_d[\xi_i|\xi_A]-\E_d \xi_i\big)^2.
	\end{align}
\end{definition}
Clearly, given $I$, the (conditional) design mean of $\xi_I$ is $\pi_I$, whereas revealing $\xi_J$
changes it to $q_{I,J}$, so $v_N^2$ can be interpreted as the average squared change in the conditional mean resulting from revealing a random half-sized set. A different way to interpret $v_N$ is via the identity 
\begin{align*}
v_N^2=\E_d(\xi_I-\pi_I)^2-\E_d(\xi_I-q_{I,J})^2,
\end{align*}
which identifies $v_N^2$ as the reduction in mean squared prediction error after the half-sized random subset is revealed.

Another interesting way to interpret $v_N$ is via the lens of Azadkia–Chatterjee coefficient of conditional dependence \cite{azadkia2021simple}. Recall for a response $R$ with law $\mu$, with $R_t=\bm 1_{\{R\ge t\}}$, the population Azadkia–Chatterjee coefficient of conditional dependence of $R$ and $W$ given $X$ is 
\begin{align*}
T(R,W\mid X)=
\frac{\int \E[\operatorname{Var}(\E[R_t\mid X,W]\mid X)]\, \d\mu(t)}
{\int \E[\operatorname{Var}(R_t\mid X)]\, \d\mu(t)},
\end{align*}
whenever the denominator is positive. Let $T_d$ denote this coefficient
under the design law given $Z^{(N)}$. For binary inclusion indicators $\xi_i \in \{0,1\}$, some simple algebra reveals
\begin{align*}
v_N^2=\bigg(\frac1N\sum_{i=1}^N\pi_i(1-\pi_i)\bigg)
T_d(\xi_I,\xi_J\mid I,J).
\end{align*}
In words, $v_N^2$ measures the conditional dependence of $\xi_I$ and $\xi_J$ given $(I,J)$ in the sense of \cite{azadkia2021simple}. We note for general $\xi_i \in [0,1]$, the above display holds with $\xi_I$ replaced by $\bm{1}_{U\leq \xi_I}$ for another $U\sim \mathrm{Unif}[0,1]$ independent of all other variables.

\subsection{Global uniform limit theorems}

As mentioned above, the uniform limit theorems in \cite[Theorems 3.1 and 3.2]{han2021complex} impose (A2-LLN) and (A2-CLT), which turn out to be insufficient. Using $v_N$ in (\ref{eq:vn}), we consider the following strengthened versions:
\begin{enumerate}[align=left, leftmargin=6em, labelwidth=5em, labelsep=1em]
	\item[(A2-LLN)'] $v_N=\smallop(1)$.
	\item[(A2-CLT)'] $\sqrt{N} v_N= \bigop(1)$.
\end{enumerate}
As will be clear below\footnote{(\ref{ineq:W_v}) follows by taking $\mathcal{H}=\{1\}$ and $\{b_i\equiv \pi_0/\pi_i\}$ in the second inequality of (\ref{eq:compare}) in Proposition \ref{prop:comparison}.}, we have
\begin{align}\label{ineq:W_v}
\E_d \sqrt{N} w_N \leq 2\pi_0^{-1}(1+\sqrt{N} v_N).
\end{align}
The above inequality (\ref{ineq:W_v}) provides quantitative justification for the claim that (A2-LLN)'-(A2-CLT)' constitute a stronger set of assumptions than (A2-LLN)-(A2-CLT).

With the above strengthened set of assumptions, we may state the corrected version of the uniform limit theorems presented in \cite[Theorems 3.1 and 3.2]{han2021complex}. We recall that for Donsker theorems, the following conditions are also imposed in \cite{han2021complex}:
\begin{itemize}
	\item[(D1)] $\G_N^\pi$ converges finite-dimensionally on
	$\mathcal F$ to a Gaussian process $\G^\pi$.
	\item[(D2)] $\G_N$ converges weakly in $\ell^\infty(\mathcal F)$ to the tight
	$P$-Brownian bridge, in the sense of \cite[Section~3.1]{han2021complex}.
\end{itemize}
\begin{theorem}\label{thm:main}
	Suppose \textup{(A1)} holds.
	\begin{enumerate}
		\item If \textup{(A2-LLN)'} holds, then \textup{(A2-LLN)} holds, and for every
		$P$-Glivenko--Cantelli class $\mathcal F$ with a measurable envelope
		$F$ satisfying $PF<\infty$, we have $\|\Prob_N^\pi-P\|_{\mathcal F}=\smallop(1)$.
		\item If \textup{(A2-CLT)'} holds, then \textup{(A2-CLT)} holds, and under
		\textup{(D1)}--\textup{(D2)} and $\sup_{f\in\mathcal F}|Pf|<\infty$,
		$\G^\pi$ has a tight version and $\G_N^\pi\rightsquigarrow\G^\pi$ in
		$\ell^\infty(\mathcal F)$.
	\end{enumerate}
\end{theorem}

The proof depends on a mechanism similar to the one adopted in \cite{han2021complex}. For i.i.d. Rademacher random variables $\varepsilon_i$, let the (conditional) Rademacher complexity over $\mathcal{H}$ be 
\begin{align*}
R_N(\mathcal H)=\E_\varepsilon\sup_{h\in\mathcal H}
\biggabs{\frac{1}{\sqrt{N}}\sum_i\varepsilon_i h(Y_i)}.
\end{align*}
The key to the proof of Theorem \ref{thm:main} is the following (conditional) maximal inequality:
\begin{proposition}\label{prop:comparison}
	For a countable class $\mathcal H\subset L_1(P)$ and fixed coefficients satisfying $|b_i|\le1$,
	\begin{equation}\label{eq:compare}
	\begin{aligned}
	&\E\bigg[\sup_{h\in\mathcal H}\biggabs{\frac1{\sqrt N}\sum_i b_i(\xi_i-\pi_i)h(Y_i)}\,\Big|\,Y^{(N)},Z^{(N)}\bigg]\\
	&\le 2R_N(\mathcal H)+\sqrt{N} v_N\cdot \sup_{h\in\mathcal H}
	\bigg(\frac1N\sum_i b_i^2h(Y_i)^2\bigg)^{1/2}\le 2(1+\sqrt{N}v_N)\cdot R_N(\mathcal H).
	\end{aligned}
	\end{equation}
\end{proposition}
We prove Proposition \ref{prop:comparison} and then Theorem \ref{thm:main} in Section \ref{sec:proof}. The proof of Proposition \ref{prop:comparison} requires a new but elementary argument. Then Theorem \ref{thm:main} follows immediately by classical empirical process techniques \cite{van1996weak}. 

Finally, we show that the growth conditions in (A2-LLN)' and (A2-CLT)' are generically tight.

\begin{proposition}\label{prop:sharp}
	Let $P$ be uniform on $[0,1]$ and
	$\mathcal F=\{f_x=\bm{1}_{\cdot \leq x}:x\in[0,1]\cap\mathbb{Q}\}$. There are
	indicator designs (i.e., $\xi_i \in \{0,1\}$) with 
	$\pi_i=1/2$ such that the following hold:
	\begin{enumerate}
		\item For every $c\in(0,1/2]$, one can have $v_N\to c$ and
		$|(\Prob_N^\pi-P)f_{1/2}|\to_P c$.
		\item For every deterministic $r_N\to\infty$ with $r_N=\smallo(\sqrt{N})$, one
		can have $\sqrt{N} v_N\sim r_N$ with (D1)-(D2) holding,
		while $\G_N^\pi$ fails to be asymptotically tight in $\ell^\infty(\mathcal F)$.
	\end{enumerate}
\end{proposition}

The proof of the above proposition can be found in Section \ref{subsec:proof_prop:sharp}. In fact, the family of designs constructed in the proof (cf. Definition \ref{def:sharp_design}) illustrates both the insufficiency of the original conditions, in that (A2-LLN)-(A2-CLT) always hold, and the sharpness of the strengthened conditions, in that the failure indicated in (1)-(2) occurs only if (A2-LLN)' or (A2-CLT)' is not satisfied.

\subsection{Local uniform limit theorems}\label{subsec:local-limits}

With the estimate in Proposition \ref{prop:comparison}, all the remaining local results in \cite[Section 3]{han2021complex} can be established under appropriate conditions on $v_N$.

To this end, following \cite[Definition~3.6]{han2021complex}, we impose an entropy condition with exponent $\alpha\in(0,2)$. Specifically, we assume that, for some $A_0<\infty$, one of the following bounds holds for all $0<\epsilon\le1$:
\begin{align}\label{cond:entropy}
\sup_Q\log \mathcal{N}(\epsilon,\mathcal F,L_2(Q))\le A_0\epsilon^{-\alpha}
\quad\text{or}\quad
\log \mathcal{N}_{[\,]}(\epsilon,\mathcal F,L_2(P))\le A_0\epsilon^{-\alpha},
\end{align}
where $Q$ ranges over finitely supported probability measures. Throughout this subsection, we write
\begin{align*}
s(f)=\pnorm{f}{L_2(P)},\qquad
\beta=1-\alpha/2,\qquad \rho_N=N^{-1/(2+\alpha)},\qquad
t_f=s(f)\vee\rho_N .
\end{align*}
The key to our local results is the following theorem.

\begin{theorem}\label{thm:local-master}
	Suppose \textup{(A1)} holds. Let $\mathcal F$ be a countable class of measurable functions such that $\sup_{f\in\mathcal F}\pnorm{f}{\infty}\leq 1$ and (\ref{cond:entropy}) holds. Then there exists some $C=C(\pi_0,A_0,\alpha)>0$ such that
	\begin{equation}\label{eq:local-master}
	\sup_{N \in \N} \E\sup_{f\in\mathcal F}
	\frac{\abs{(\Prob_N^\pi-P)f}}
	{N^{-1/2}t_f^\beta+v_N t_f}\le C.
	\end{equation}
\end{theorem}

The proof of this theorem makes essential use of Proposition \ref{prop:comparison} and can be found in Section \ref{sec:proof}. Using Theorem \ref{thm:local-master}, we may easily obtain local uniform limit theorems analogous to those in \cite[Theorems 3.7-3.9]{han2021complex}.

\begin{corollary}\label{cor:local-modulus}
	Suppose \textup{(A1)} holds. Let $\mathcal F$ be a countable class of measurable functions such that $\sup_{f\in\mathcal F}\pnorm{f}{\infty}\leq 1$ and (\ref{cond:entropy}) holds. Let $\delta_N$ be deterministic and satisfy $\rho_N\le\delta_N\le1$.
	If $\sqrt N\,v_N\delta_N^{\alpha/2}=\bigop(1)$, then
	$\sup_{s(f)\le\delta_N} {|\G_N^\pi f|}/{t_f^\beta}=\bigop(1)$.
\end{corollary}
\begin{proof}
	Let $M_N$ denote the supremum inside the expectation in
	\eqref{eq:local-master}. Then $M_N=\bigop(1)$, and for every $f$, we have
	$|\G_N^\pi f|\le M_N(t_f^\beta+\sqrt{N} v_N t_f)$.
	On the indicated ball, $t_f^{1-\beta}\le\delta_N^{\alpha/2}$, which
	proves the desired estimate. Under \textup{(A2-CLT)'}, we may take
	$\delta_N=1$.
\end{proof}

In particular, under \textup{(A2-CLT)'}, Corollary \ref{cor:local-modulus} implies that the modulus
$t^{1-\alpha/2}$ in \cite[Theorem~3.7]{han2021complex} holds throughout the range
$\rho_N\le s(f)\le1$.

\begin{corollary}\label{cor:local-ratios}
	Suppose \textup{(A1)} holds. Let $\mathcal F$ be a countable class of measurable functions such that $\sup_{f\in\mathcal F}\pnorm{f}{\infty}\leq 1$ and (\ref{cond:entropy}) holds.
	\begin{enumerate}
		\item We have
		\begin{equation}\label{eq:local-ratio-l2}
		\frac{1}{\rho_N+v_N}
		\sup_{f\in\mathcal F}\frac{|(\Prob_N^\pi-P)f|}{t_f}
		=\bigop(1).
		\end{equation}
		\item Suppose further that $0\le f\le1$ for every $f\in\mathcal F$. For any
		deterministic $a_N$ satisfying $\rho_N^2\le a_N\le1$, let
		$d_N(a_N)=({\rho_N^2}/{a_N})^{(2+\alpha)/4}
		+{v_N}/{\sqrt{a_N}}$.
		Then
		\begin{equation}\label{eq:local-ratio-mean}
		\frac{1}{d_N(a_N)}\sup_{Pf\ge a_N}
		\left|\frac{\Prob_N^\pi f}{Pf}-1\right|=\bigop(1).
		\end{equation}
	\end{enumerate}
\end{corollary}
\begin{proof}
	For (1), note ${|(\Prob_N^\pi-P)f|}/{t_f}\leq M_N(N^{-1/2} t_f^{\beta-1}+v_N)$ and use
	$N^{-1/2}t_f^{\beta-1}\le N^{-1/2}\rho_N^{\beta-1}=\rho_N$.
	For (2), let $u=Pf\ge a_N$. Since $Pf^2\le u$ and $\rho_N\le\sqrt u$,
	we have $t_f\le\sqrt u$. Thus
	${|(\Prob_N^\pi-P)f|}/{u}
	\le M_N\bigl(N^{-1/2}u^{\beta/2-1}+v_Nu^{-1/2}\bigr)
	\le M_N d_N(a_N)$,
	where $1-\beta/2=(2+\alpha)/4$ and
	$N^{-1/2}=(\rho_N^2)^{(2+\alpha)/4}$.
\end{proof}

Corollary \ref{cor:local-ratios} has two direct consequences.
\begin{itemize}
	\item By (\ref{eq:local-ratio-l2}), $v_N=\bigop(\rho_N)$ gives the rate $\rho_N$ in
	\cite[Eqn. (3.2) of Theorem 3.8]{han2021complex} for $s(f)\ge\rho_N$.
	\item By (\ref{eq:local-ratio-mean}), the relative error is $\smallop(1)$ when
	$a_N/\rho_N^2\to\infty$ and $v_N/\sqrt{a_N}=\smallop(1)$.
	For each deterministic $L_N\to\infty$, this gives the conclusion of
	\cite[Eqn. (3.3) of Theorem 3.8]{han2021complex} at the cutoff $L_N\rho_N$ if
	$v_N=\bigop(\sqrt{\rho_N})$ and at the smaller cutoff $L_N\rho_N^2$
	if $v_N=\bigop(\rho_N)$.
\end{itemize}

\begin{corollary}\label{cor:local-wclt}
	Suppose \textup{(A1)}, \textup{(A2-CLT)'}, and \textup{(D1)} hold. Let $\mathcal F$ be a countable class of measurable functions such that $\sup_{f\in\mathcal F}\pnorm{f}{\infty}\leq 1$ and (\ref{cond:entropy}) holds. Let $b_N\to0$ be deterministic with $b_N\gtrsim\rho_N$. Let
	$\phi:[0,1]\to(0,\infty)$ satisfy (i) $\inf_{\delta\le t\le1}\phi(t)>0$ for all $0<\delta<1$ and (ii) ${\phi(t)}/{t^{1-\alpha/2}}\to \infty$ as $t \downarrow 0$.
	Then the following convergence holds in $\ell^\infty(\mathcal F)$, with
	a tight measurable version of the limit:
	\begin{equation}\label{eq:local-wclt}
	\left\{\frac{\G_N^\pi f}{\phi(s(f))}
	\bm 1_{\{s(f)>b_N\}}:f\in\mathcal F\right\}
	\ \rightsquigarrow \left\{\frac{\G^\pi f}{\phi(s(f))}:f\in\mathcal F\right\}.
	\end{equation}
\end{corollary}

\begin{proof}[Proof sketch]
	Either entropy condition in (\ref{cond:entropy}) implies \textup{(D2)}
	(cf. \cite[Section~2.5]{van1996weak}), so
	Theorem~\ref{thm:main} gives $\G_N^\pi\rightsquigarrow\G^\pi$
	in $\ell^\infty(\mathcal F)$. By Corollary~\ref{cor:local-modulus}
	with $\delta_N=1$ and $b_N\gtrsim\rho_N$, we have
	$W_N=\sup_{s(f)>b_N} {|\G_N^\pi f|}/{s(f)^\beta}=\bigop(1)$.
	It follows that (i) $W=\sup_{s(f)>0}|\G^\pi f|/s(f)^\beta<\infty$ almost
	surely and (ii) $\sup_{b_N<s(f)\leq \delta} {|\G_N^\pi f|}/{\phi(s(f))}\leq W_N\cdot \sup_{0<t\leq \delta}(t^\beta/\phi(t))$.
	The latter bound gives asymptotic equicontinuity since, for any $\epsilon>0$, we have
	$\lim_{\delta \downarrow 0}\limsup_{N} \Prob\big(\sup_{b_N<s(f)\leq \delta} {|\G_N^\pi f|}/{\phi(s(f))}>\epsilon \big) = 0$.
	This completes the proof of \eqref{eq:local-wclt}.
\end{proof}

Corollary \ref{cor:local-wclt} removes the factor $\sqrt{\log \log (1/t)}$ from the growth condition on $\phi(t)$ as $t\downarrow 0$ in \cite[Eqn. (3.4) of Theorem 3.9]{han2021complex}. This improvement follows from the use of Theorem \ref{thm:local-master} in place of a peeling argument based on Talagrand-type inequalities.

\subsection{Sampling designs in \cite{han2021complex} revisited}\label{sec:ex}
We fix the observations $Z^{(N)}$. We only provide here a brief description of the sampling designs; full details can be found in \cite[Section 2.2]{han2021complex}.
\begin{example}[Sampling without replacement]
	We sample an $n$-subset uniformly from $U_N$. We shall compute $v_N^2$ below. Let $p=n/N$. Given $J$ with $\abs{J}=\floor{N/2}=m$ and
	$S_m=\sum_{j\in J}\xi_j$, the remaining $n-S_m$ units are drawn
	uniformly from $J^c$. Thus $q_{I,J}=(n-S_m)/(N-m)$, and $v_N^2=\E_d \var_d(S_m| J)/(N-m)^2$. As $\var_d(S_m| J)=mp(1-p)(N-m)/(N-1)$ by the standard hypergeometric law, for $N\ge2$ we obtain $
	v_N^2=\frac{m\,p(1-p)}{(N-1)(N-m)}\le\frac{1}{4(N-1)}$. 
\end{example}

\begin{example}[Bernoulli sampling]
	The $\xi_i$ are independent Bernoulli random variables under the design law, so $q_{I,J}=\pi_I$
	and $v_N=0$ trivially.
\end{example}

\begin{example}[Rejective and high entropy sampling]\label{ex:rejective}
	The rejective sampling design $\mathfrak r$ is the product Bernoulli law with parameters $p_i$,
	$\sum_i p_i=n$, conditioned on $n$ inclusions. Let
	$D(\mathfrak p\|\mathfrak r)=\sum_s\mathfrak p(s)\log\{\mathfrak p(s)/\mathfrak r(s)\}$ be the Kullback-Leibler divergence between $\mathfrak{p}$ and $\mathfrak{r}$. We shall prove in Section \ref{subsec:proof_lem:reject} that if $\mathfrak r$ is the rejective sampling design with the same inclusion
	probabilities as $\mathfrak p$, then under $\mathfrak p$, for some universal constant $c_0>0$,
	\begin{align}\label{lem:reject}
	Nv_N^2\le 2D(\mathfrak p\|\mathfrak r)+c_0.
	\end{align}
	Clearly, the divergence equals zero for the rejective design $\mathfrak{r}$ and tends to zero
	under the high-entropy assumption of \cite[Example~2.3]{han2021complex}. More
	generally, $D(\mathfrak p\|\mathfrak r)=\bigo(1)$ gives $\sqrt{N} v_N=\bigo(1)$. 
	
	In this example, the uniform subgaussian condition \cite{popov2026comment} is not automatically satisfied for high entropy designs $\mathfrak{p}$ with $D(\mathfrak p\|\mathfrak r)=\smallo(1)$.\footnote{For even $N$, fix $H\subset U_N$ with $|H|=N/2$. Let
		$\mathfrak r$ be uniform on the $N/2$-subsets of $U_N$,
		$\mathfrak h=(\delta_H+\delta_{H^c})/2$, and
		$\mathfrak p=(1-N^{-2})\mathfrak r+N^{-2}\mathfrak h$.
		Then $\pi_i=1/2$ for all $i$ and, by convexity,
		$D(\mathfrak p\|\mathfrak r)\le N^{-2}D(\mathfrak h\|\mathfrak r)
		=N^{-2}\log\bigl[\binom{N}{N/2}/2\bigr]\to0$.
		
		On the other hand, for $a=N^{-1/2}(\mathbf 1_H-\mathbf 1_{H^c})$,
		$\mathfrak p\bigl(\sum_i a_i(\xi_i/\pi_i-1)=\sqrt N\bigr)
		=\mathfrak p(\{H\})\ge 1/(2N^2)$, so the subgaussian parameter (defined in (\ref{def:sub-gaussian})) satisfies
		$B_N^2\ge N/2\log(2N^2)\to\infty$.}
	
\end{example}

\begin{example}[Stratified sampling]\label{ex:stratified}
	Fix $k \in \N$. Let $U_N(1),\ldots,U_N(k)$ be a partition of $U_N$.
	Independently across strata, draw a uniform $n_\ell$-subset $s_\ell$ of
	$U_N(\ell)$. Let $\xi_i^{(\ell)}=\bm{1}_{i \in s_\ell}$ and 
	$\pi_i^{(\ell)}=\E_d \xi_i^{(\ell)}$ and write
	$v_N^{(\ell),2}$ for (\ref{eq:vn}) applied to $\{(\xi_i^{(\ell)},\pi_i^{(\ell)}): i \in [N]\}$.
	We will show in Section \ref{subsec:proof_ex:stratified} that 
	$N v_N^{(\ell),2}\le 1/2$ for every $\ell \in [k]$ and, furthermore, that $
	v_N^2=\sum_{\ell=1}^k v_N^{(\ell),2}$. 
	In particular, $Nv_N^2\le k/2$, so both (A2-LLN)' and
	(A2-CLT)' hold when $k=\bigo(1)$. 
	
	A similar bound holds for stratified sampling with overlaps as in 
	\textup{[HW21, Example~2.5]}. We omit the details.
\end{example}

\subsection{A refinement of $v_N$}\label{subsec:gen_v_N}
We fix  $Z^{(N)}$. Let the \emph{subgaussian parameter} $B_N\geq 0$ of the design variable $\xi^{(N)}$ be defined by 
\begin{align}\label{def:sub-gaussian}
B_N^2 \equiv \sup_{a \in \R^N \setminus \{0\}} \frac{2}{\pnorm{a}{}^2} \log \E_d \exp\bigg\{\sum_{i=1}^N a_i\bigg(\frac{\xi_i}{\pi_i}-1\bigg)\bigg\}.
\end{align}
Following \cite{popov2026comment}, we say that $\xi^{(N)}$ satisfies a uniform subgaussian condition if and only if $\sup_{N \in \N} B_N\leq B$ a.s. for some $B>0$.

A further refinement of $v_N$ was suggested by GPT-6.2 Astra Pro in connection with this uniform subgaussian condition. Let $u_N\geq 0$ be defined by
\begin{equation}\label{eq:pred}
u_N^2=\sup_{c=(c_A)}\frac{\E_d(\E_d[\xi_I\mid I,J, c_J(\xi_J)]-\pi_I)^2}
{\E_d|c_J(\xi_J)|},
\end{equation}
where the supremum ranges over all families $c=(c_A)_{A \subset U_N: \abs{A}=\floor{N/2}}$ such that each $c_A:[0,1]^A\to\mathcal \bigcup_{m\ge1}\{0,1\}^m$ is Borel measurable with finite image and no word in its image is a proper initial segment of another.

Intuitively, $v_N^2$ in (\ref{eq:vn}) is the reduction in mean squared error when predicting $\xi_I$ after observing $\xi_J$, whereas $u_N^2$ above is the largest such reduction per expected bit when $\xi_J$ is reported through a binary code. Interestingly, GPT-6.2 Astra has proven the following results:
\begin{enumerate}
	\item For every design, $u_N\le v_N$.
	\item Theorem~\ref{thm:main} holds with $u_N$ in place of $v_N$ in both parts.
	\item Suppose the design variable $\xi^{(N)}$ has subgaussian parameter $B_N$. Then $\sqrt{N} u_N\le 4 B_N$.
	\item There are fixed-size designs $\xi^{(N)}$ satisfying
	\textup{(A1)} and $\sqrt{N} u_N=\bigo(1)$ for which $\liminf_N v_N\ge 1/4$ and
	the subgaussian parameters satisfy $B_N\gtrsim \sqrt{N/\log N}\to \infty$.
\end{enumerate}
In words, $\sqrt{N} u_N = \bigop(1)$ is strictly weaker than the uniform subgaussian condition in \cite{popov2026comment}. From a different perspective, (3) above also indicates that the uniform subgaussian condition targets the scale of a Donsker theorem for $\G_N^\pi$, which usually requires far stronger conditions than does a Glivenko-Cantelli theorem.

To keep the presentation simple, we omit further details of this technical detour. Interested readers may prompt GPT directly for the details of the proofs.

\subsection{AI use disclosure}
GPT-6.2 Astra Pro is used to assist with the calculations of $v_N^2$ in Proposition \ref{prop:sharp} and (\ref{lem:reject}), the technical exploration in Section \ref{subsec:gen_v_N}, and English-language editing.

\section{Proofs of the main corrections}\label{sec:proof}

In this section, we prove Proposition \ref{prop:comparison} first and then prove Theorems \ref{thm:main} and \ref{thm:local-master}.

\subsection{Proof of Proposition \ref{prop:comparison}}

In the proof, we fix the observations $(Y^{(N)},Z^{(N)})$ and use $\E_d$ to integrate over the design and the independent permutation with these observations held fixed. We take $\epsilon_i$ to be i.i.d. Rademacher random variables throughout. We also need the following notation:
\begin{itemize}
	\item We write $q_{i,A}=\E_d[\xi_i\mid\xi_A]$ for $i \notin A$. 
	\item For each $0\le l<N$, draw $J$ uniformly from all subsets of $U_N$ of cardinality $l$, and then draw $I$
	uniformly from $J^c$.
	Let $v_{N,l}^2$ denote the quantity in (\ref{eq:vn}) for this choice of $(I,J)$. So $v_N=v_{N,\lfloor N/2\rfloor}=v_{N,m}$.
\end{itemize}
\begin{lemma}\label{lem:vn-mono}
	It holds that $v_{N,0}\leq v_{N,1}\leq \cdots\leq v_{N,N-1}$.
\end{lemma}
\begin{proof}
	If $A\subseteq B$ and $i\notin B$, then $\E_d[q_{i,B}\mid\xi_A]=q_{i,A}$ and therefore $\E_d(q_{i,B}-q_{i,A})(q_{i,A}-\pi_i)=0$. This means
	\begin{align*}
	\E_d(q_{i,B}-\pi_i)^2-\E_d(q_{i,A}-\pi_i)^2
	=\E_d(q_{i,B}-q_{i,A})^2.
	\end{align*}
	Let $(i_1,\ldots,i_N)$ be a uniform permutation independent of the
	design and set $J_l=\{i_1,\ldots,i_l\}$, $J_0=\varnothing$. Thus for $k>l$, $\E_d(q_{i_k,J_l}-\pi_{i_k})^2=v_{N,l}^2$ by \eqref{eq:vn}. Now averaging the above identity over $(i_N,J_l,J_{l+1})$ for $0\leq l<N-1$ proves that $v_{N,l+1}^2-v_{N,l}^2=\E_d(q_{i_N,J_{l+1}}-q_{i_N,J_l})^2\ge 0$.
\end{proof}

We also need the following elementary inequality.
\begin{lemma}\label{lem:rademacher_var}
	Let $V=\sum_i t_i\varepsilon_i$ and $\sigma^2=\sum_it_i^2$. Then $\sigma\leq \sqrt{3} \E_\varepsilon \abs{V}$. 
\end{lemma}
\begin{proof}
	As $\E V^4=3\sigma^4-2\sum_i t_i^4\leq 3\sigma^4$,  $\sigma^2=\E_\varepsilon V^2\le(\E_\varepsilon|V|)^{2/3}(\E_\varepsilon V^4)^{1/3}\leq (\E_\varepsilon|V|)^{2/3}(3\sigma^4)^{1/3}$, proving the claim.  
\end{proof}

\begin{proof}[Proof of Proposition \ref{prop:comparison}]
	Let us split the (uniformly random) permutation $(i_1,\ldots,i_N)$ into two blocks after $m=\lfloor N/2\rfloor$ positions. In either
	block $(j_1,\ldots,j_s)$, we let
	$A_{j_r}=\{j_1,\ldots,j_{r-1}\}$ and $q_{j_r}=q_{j_r,A_{j_r}}$. Let $a_i(h)=N^{-1/2}h(Y_i)$.
	
	\smallskip\noindent\emph{Step 1.} In this step, we shall provide a bound for $\E_d\bigpnorm{\sum_i b_i(q_i-\pi_i)a_i}{\mathcal H}$. Clearly, the pair $(j_r,A_{j_r})$ has the same law as $(i_r,J_{r-1})$ in each block, so by definition $\E_d(q_{j_r}-\pi_{j_r})^2 = v_{N,r-1}^2$.
	Now the monotonicity in Lemma \ref{lem:vn-mono} yields $
	\E_d\sum_i(q_i-\pi_i)^2
	=\sum_{l=0}^{m-1}v_{N,l}^2+\sum_{l=0}^{N-m-1}v_{N,l}^2\le Nv_N^2$, and therefore Cauchy--Schwarz yields
	\begin{align}\label{ineq:proof_comparison_step1}
	\E_d\biggpnorm{\sum_i b_i(q_i-\pi_i)a_i}{\mathcal H}
	\le\sqrt{N}v_N\cdot \sup_{h \in \mathcal{H}}\Big(\sum_i b_i^2a_i(h)^2\Big)^{1/2}.
	\end{align}
	
	\noindent\emph{Step 2.} 
	In this step, we shall provide a bound for $\E_d\pnorm{\sum_i b_i(\xi_i-q_i)a_i}{\mathcal H}$.

	Let us condition on the permutation and fix one block $(j_1,\ldots,j_s)$. We need some further notation: 
	\begin{itemize}
		\item Let
		$\mathcal A_r=\sigma(\xi_{j_1},\ldots,\xi_{j_r})$, with $\mathcal A_0$
		trivial. 
		\item Let $e_r=b_{j_r}(\xi_{j_r}-q_{j_r})$. Then $|e_r|\le1$ and
		$\E_d[e_r\mid\mathcal A_{r-1}]=0$.
		\item Let $S_r=\sum_{k\le r}e_k a_{j_k}$ and
		$S_0=0$.
	\end{itemize}
	For any convex function $\Phi$, we take the two endpoints $S_{r-1}\pm a_{j_r}$ with respective weights
	$(1\pm e_r)/2$ and then take the conditional expectation to obtain 
	\begin{align}\label{ineq:proof_comparison_step2_1}
	\E_d[\Phi (S_{r})\mid\mathcal A_{r-1}] &= \E_d[\Phi (S_{r-1}+e_r a_{j_r})\mid\mathcal A_{r-1}]
	\le \{\Phi(S_{r-1}+a_{j_r})+\Phi (S_{r-1}-a_{j_r}) \}/2.
	\end{align}
	We now apply (\ref{ineq:proof_comparison_step2_1}) to the convex function
	$\Phi_r(x)=\E_\varepsilon\bigpnorm{x+\sum_{k=r+1}^{s}\varepsilon_{j_k}a_{j_k}}{\mathcal H}$ and note that the RHS = $\{\Phi_r(S_{r-1}+a_{j_r})+\Phi_r (S_{r-1}-a_{j_r})\}/2 = \Phi_{r-1}(S_{r-1})$, which gives
	\begin{align*}
	\E_d[\Phi_r(S_r)\mid\mathcal A_{r-1}]
	\le \Phi_{r-1}(S_{r-1}).
	\end{align*}
	Iterating the above inequality from $r=s$ down to $r=1$ and using the facts that $\Phi_s(x)=\pnorm{x}{\mathcal{H}}$ and $S_0 = 0$, we have $
	\E_d\|S_s\|_{\mathcal H}\le\Phi_0(0) = \E_\varepsilon\bigpnorm{\sum_{k=1}^{s}\varepsilon_{j_k}a_{j_k}}{\mathcal H} \leq \E_\varepsilon\bigpnorm{\sum_{i=1}^{N}\varepsilon_{i}a_{i}}{\mathcal H} = R_N(\mathcal H)$. 
	Summing the two block bounds proves that
	\begin{align}\label{ineq:proof_comparison_step2}
	\E_d\biggpnorm{\sum_i b_i(\xi_i-q_i)a_i}{\mathcal H}\leq 2 R_N(\mathcal H).
	\end{align}
	\noindent\emph{Step 3.} The first inequality of (\ref{eq:compare}) follows from the identity $\sum_i b_i(\xi_i-\pi_i)a_i= \sum_i b_i(\xi_i-q_i)a_i+ \sum_i b_i(q_i-\pi_i)a_i$ and the proven estimates in (\ref{ineq:proof_comparison_step1}) and (\ref{ineq:proof_comparison_step2}). The second inequality of (\ref{eq:compare}) follows by a further application of Lemma \ref{lem:rademacher_var} upon adjusting constants.
\end{proof}

\subsection{Proof of Theorem \ref{thm:main}}
Given Proposition \ref{prop:comparison}, the proof is entirely classical and does not contain new ideas. We spell out some details for the convenience of the reader.

\noindent (1). For $M>0$, by taking $b_i=(\pi_0/\pi_i)\bm1_{\{F(Y_i)\le M\}}$ in the first inequality of
\eqref{eq:compare} and using $|\xi_i-\pi_i|\le1$ on $\{F>M\}$, we have
\begin{align*}
\pi_0\E\|\Prob_N^\pi-\Prob_N\|_{\mathcal F}
\le 2N^{-1/2}\E R_N(\mathcal F)+M\E v_N
+PF\bm1_{\{F>M\}}.
\end{align*}
As $N \to \infty$, the first term vanishes as $\E R_N(\mathcal F)/\sqrt N\le2\E\|\Prob_N-P\|_{\mathcal F}+PF/\sqrt N\to0$, and the second vanishes since $v_N\to_P0$ and
$0\le v_N\le1$. Finally, letting $M\to\infty$ proves the claimed Glivenko-Cantelli theorem.
For $\mathcal F=\{1\}$, this gives $w_N=\smallop(1)$.

\noindent (2). 
With $b_i=\pi_0/\pi_i$, we have $\pi_0(\G_N^\pi-\G_N)(h) = N^{-1/2}\sum_{i=1}^N b_i(\xi_i-\pi_i) h(Y_i)$. Then the second inequality of \eqref{eq:compare} implies that $ \E_d \pnorm{\G_N^\pi-\G_N}{\mathcal{H}}\leq (2/\pi_0)(1+\sqrt{N}v_N) \E_d R_N(\mathcal{H})$. Consequently, for any $K,\epsilon>0$,
\begin{align}\label{eq:probability-bound}
\Prob(\|\G_N^\pi-\G_N\|_{\mathcal H}>\epsilon)&\leq \Prob(Nv_N^2>K)+ \E \bm{1}_{Nv_N^2\leq K}\Prob_d(\|\G_N^\pi-\G_N\|_{\mathcal H}>\epsilon)\nonumber \\
& \le \Prob(Nv_N^2>K)+2(\pi_0 \epsilon)^{-1}(1+\sqrt{K})\,\E R_N(\mathcal H).
\end{align}
For $\mathcal H=\{1\}$, the norm on the left is $\sqrt{N} w_N $. Since
$R_N(\{1\})\le1$ and $\sqrt{N}v_N=\bigop(1)$, this proves $\sqrt{N}w_N=\bigop(1)$.

Let $\mathcal F_\delta=\{f-g:f,g\in\mathcal F,\ \pnorm{f-g}{L_2(P)}<\delta\}$. Now applying \eqref{eq:probability-bound} to $\mathcal H=\mathcal F_\delta$ and using the asymptotic equicontinuity $
\lim_{\delta\downarrow0}\limsup_N\E R_N(\mathcal F_\delta) \vee \Prob(\|\G_N\|_{\mathcal{F}_\delta}>\epsilon)
=0$, we obtain 
\begin{align*}
\lim_{\delta\downarrow0}\limsup_N\Prob(\|\G_N^\pi\|_{\mathcal F_\delta}>2\epsilon) 
& \le \lim_{\delta\downarrow0}\limsup_N \Prob(\|\G_N^\pi-\G_N\|_{\mathcal{F}_\delta}>\epsilon) + \lim_{\delta\downarrow0}\limsup_N \Prob(\|\G_N\|_{\mathcal{F}_\delta}>\epsilon)\\
& \leq \lim_K \limsup_N\Prob(Nv_N^2>K) =  0.
\end{align*}
The claimed Donsker theorem now follows by (D1). \qed

\subsection{Proof of Theorem \ref{thm:local-master}}

\begin{lemma}\label{lem:local-iid}
	Let $\mathcal H_N=\{f/t_f^\beta:f\in\mathcal F\}$. Under the assumptions on $\mathcal{F}$ in Theorem \ref{thm:local-master}, 
	\[
	\E\pnorm{\G_N}{\mathcal H_N}
	+\E R_N(\mathcal H_N)
	+\E\sup_{f\in\mathcal F}\frac{\pnorm{f}{L_2(\Prob_N)}}{t_f}
	\le C(A_0,\alpha).
	\]
\end{lemma}

\begin{proof}
	We write $X_N f$ for either $\G_N f$ or
	$N^{-1/2}\sum_i\varepsilon_i f(Y_i)$ and let
	$Z(t)=\sup_{s(f)\le t}|X_N f|$. By standard local maximal inequalities
	(cf. \cite{van1996weak} and \cite{van2011local}), for $\rho_N\le t\le1$ we have
	$\E Z(t)\le C\bigl(t^\beta+N^{-1/2}t^{2\beta-2}\bigr)
	\le C't^\beta$,
	where the second inequality follows from $N^{-1/2}=\rho_N^{2-\beta}\le t^{2-\beta}$.
	By Talagrand's concentration inequality (cf. \cite{gine2015mathematical}),
	for every $u\ge1$ the following bound holds with probability at least $1-e^{-u}$:
	\begin{align*}
	Z(t)\le \E Z(t)+
	C\big\{ \bigl(t^2+N^{-1/2}\E Z(t)\bigr)^{1/2}\sqrt{u}
	+N^{-1/2}u\big\}.
	\end{align*}
	Since $N^{-1/2}t^\beta\le t^2$, taking $u=x t^{-\alpha}$ yields
	$\Prob (Z(t)>C x t^\beta)\le e^{-x t^{-\alpha}}$ for $x\ge1$.
	A standard peeling argument over the shells $\{t_{j+1}<t_f\leq t_j\}$
	with $t_j =2^{-j}$ gives
	\begin{align*}
	\Prob \bigg(\sup_f\frac{|X_N f|}{t_f^\beta}>C' x\bigg)
	\le\sum_{j=0}^{\infty}e^{-x2^{\alpha j}}
	\le C_\alpha e^{-x},\qquad x\ge1.
	\end{align*}
	Integrating this tail bound proves the first two bounds.
	
	For the third term, since
	$\pnorm{f}{L_2(\Prob_N)}^2  = \pnorm{f}{L_2(\Prob)}^2+N^{-1/2} \G_N(f^2)$
	and $Pf^2\leq t_f^2$, it suffices to consider the term $\G_N(f^2)$.
	Applying the first bound to $\mathcal{F}^2$ (which satisfies the same entropy exponent) and using
	$t_{f^2}^\beta \leq t_f^\beta \leq N^{1/2} t_f^2$, we obtain
	\begin{align*}
	\E \sup_{f\in\mathcal F} \frac{\abs{N^{-1/2}\G_N(f^2)}}{t_{f}^2}\leq \E \sup_{f\in\mathcal F} \frac{\abs{\G_N(f^2)}}{t_{f^2}^\beta} \leq C.
	\end{align*}
	The claimed estimate for the third term follows.
\end{proof}

\begin{proof}[Proof of Theorem~\ref{thm:local-master}]
	Condition on $(Y^{(N)},Z^{(N)})$.
	Applying the first inequality of Proposition~\ref{prop:comparison} with
	$b_i=\pi_0/\pi_i$ and the class
	$\mathcal H=\{f/(t_f^\beta+ \sqrt{N}v_N t_f): f\in\mathcal F\}$, we obtain
	\begin{align*}
	\pi_0\,\E \big[\pnorm{\G_N^\pi-\G_N}{\mathcal H}\mid Y^{(N)},Z^{(N)}\big]
	&\le 2R_N(\mathcal H)
	+\sqrt{N}v_N\cdot \sup_{h\in\mathcal H}\pnorm{h}{L_2(\Prob_N)}\\
	&\leq 2R_N(\mathcal H_N)+ \sup_f\pnorm{f}{L_2(\Prob_N)}/t_f.
	\end{align*}
	Since $\pnorm{\G_N}{\mathcal H}\le\pnorm{\G_N}{\mathcal H_N}$,
	taking expectations and applying Lemma~\ref{lem:local-iid} gives
	\eqref{eq:local-master}.
\end{proof}

\section{Proofs of other results}

In this section, we provide the remaining proofs that compute $v_N^2$ in various settings. 

\subsection{Proof of Proposition~\ref{prop:sharp}}\label{subsec:proof_prop:sharp}

The following sampling design is inspired by the construction of the counterexample in \cite{popov2026comment}.

\begin{definition}\label{def:sharp_design}
	Consider the following sampling design:
	\begin{enumerate}
		\item Fix $a \in (0,1]$ and a rational $u \in (0,1/2]\cap \mathbb{Q}$, both of which may depend on $N$. 
		\item Draw $Y_1,\ldots,Y_N\sim \mathrm{Unif}[0,1]$ independently.
		\item Independently, draw i.i.d. Rademacher variables $R_1,\ldots,R_N$. 
		\item Let $Z_i=(Y_i,R_i)$, and set $S_i= \bm{1}_{Y_i\le u} - \bm{1}_{u<Y_i\le 2u} + R_i \bm{1}_{Y_i>2u}$.
		\item Independently of $Z^{(N)}$, draw a Rademacher variable $B$ and independent
		signs $U_1,\ldots,U_N$ with $\Prob(U_i=1)=(1+a)/2$, independent
		of $B$.
		\item Include $i$ if
		$B S_i U_i=1$ (i.e., use the same $B$ for every unit), so that
		\begin{align*}
		\xi_i=(1+B S_i U_i)/2,\qquad
		\Prob(\xi_i=1\mid B,Z^{(N)})=(1+BS_i a)/2.
		\end{align*}
	\end{enumerate}
\end{definition}

It is easy to see that averaging over $B$ gives
$\pi_i=\E[\xi_i\mid Z^{(N)}]=1/2$.

\begin{lemma}\label{lem:sharp_v_N}
	For the sampling design in Definition \ref{def:sharp_design} and $N\geq 2$, we have
	\begin{align*}
	\biggabs{ \frac{v_N^2}{a^2/4}-1} \leq \frac{1-a^2}{a^2\floor{N/2}}.
	\end{align*}
\end{lemma}
\begin{proof}
	Fix a set $A$ of $m=\floor{N/2}$ labels and $i\notin A$. We write
	$q_{i,A}=\E [\xi_i\mid Z^{(N)},\xi_A]$. For $j\in A$, we let $V_j=BU_j$. We then let $M_A=\E[B\mid V_A]$. We shall first show
	\begin{align}\label{eq:sharp_v_N_1}
	\E\big[(q_{i,A}-\pi_i)^2\mid Z^{(N)}\big] 
	=a^2\E M_A^2/4.
	\end{align}
	To see (\ref{eq:sharp_v_N_1}), note the following:
	\begin{itemize}
		\item $
		V_j=(2\xi_j-1)S_j$ and $\xi_j=(1+S_jV_j)/2$.
		\item The measurability of $S_j$ with respect to $Z^{(N)}$ gives
		$\sigma(Z^{(N)},\xi_A)=\sigma(Z^{(N)},V_A)$. 
		\item Since $i\notin A$, $U_i$ is
		independent of $(B,V_A,Z^{(N)})$. 
		\item Also, $(B,V_A)$ is independent
		of $Z^{(N)}$.
	\end{itemize} 
	Thus we may compute 
	\begin{align*}
	2q_{i,A}-1
	=S_i\,\E[BU_i\mid Z^{(N)},V_A] &=S_i\,\E \big[
	B\,\E[U_i\mid B,Z^{(N)},V_A]\mid Z^{(N)},V_A\big]\\
	&=aS_i\,\E[B\mid Z^{(N)},V_A]=aS_iM_A .
	\end{align*}
	(\ref{eq:sharp_v_N_1}) now follows by squaring and then taking the conditional expectation of the above display, using the facts that $S_i^2=1$, $M_A$ is independent of $Z^{(N)}$ and $\pi_i=1/2$. 
	
	Now, as the joint law of $B$ and the $m$ signs $(BU_j)_{j\in A}$ is the
	same for every $A$ of size $m$, the RHS of (\ref{eq:sharp_v_N_1}) 
	is the same for every admissible pair $(i,A)$. Averaging over
	$(I,J)$ in (1.1) gives $4v_N^2/a^2=\E M_A^2$. It therefore remains to provide a bound for $1-\E M_A^2$.
	
	To this end, we let $T_A=(am)^{-1}\sum_{j\in A}V_j$. Note that for every
	function $g(V_A)$, $
	\E(B-M_A)g(V_A)
	=\E \left[g(V_A)\E[B-M_A\mid V_A]\right]=0$. 
	Taking $g=M_A$ and $g=M_A-T_A$ gives 
	\begin{align*}
	0\leq 1-\E M_A^2&=\E (B-M_A)^2 = 
	\E(B-T_A)^2-\E(M_A-T_A)^2\\
	&\leq \E (B-T_A)^2
	=\frac{1}{a^2m^2}\,
	\E \bigg(\sum_{j\in A}(U_j-a)\bigg)^2
	=\frac{1-a^2}{a^2m},
	\end{align*}
	since the $U_j$ are independent with mean $a$ and variance $1-a^2$. The claim follows.
\end{proof}

\begin{proof}[Proof of Proposition~\ref{prop:sharp}]
	For $x=u$, as $S_i=1$ on $\{Y_i\le u\}$, we have
	$(\xi_i/\pi_i) f_u(Y_i)=2\xi_i f_u(Y_i)=(1+BU_i)\mathbf 1_{\{Y_i\le u\}}$.
	Given $B$, these variables are i.i.d.\ with mean $(1+Ba)u$
	and variance at most $4u$. Since $Pf_u=u$, we then have the estimate
	\begin{equation}\label{eq:sharpness-moving-threshold}
	\E 
	\bigl(\G_N^\pi f_u-B\sqrt N\,a u\bigr)^2
	\le 4u .
	\end{equation}
	We now make the following choices of $a,u$:
	\begin{itemize}
		\item For \textup{(1)}, we let $a=2c$ and $u=1/2$. Then $v_N\to c$
		by Lemma \ref{lem:sharp_v_N}, and  \eqref{eq:sharpness-moving-threshold}
		gives $
		\E 
		\bigl((\Prob_N^\pi-P)f_{1/2}-Bc\bigr)^2
		\le 2/N$. 
		Since $|B|=1$, we have
		$\abs{(\Prob_N^\pi-P)f_{1/2}}\to_P c$.
		
		\item For \textup{(2)}, for all sufficiently large $N$, we let $
		a_N={2r_N}/{\sqrt N}$ and $
		u_N={1}/{\lceil 2r_N\rceil}$.
		As $r_N=\smallo(\sqrt N)$ and $r_N\to\infty$, we have $0<a_N\le1$
		eventually and $Na_N^2=4r_N^2\to\infty$. Thus
		$\sqrt N\,v_N\sim r_N$ by Lemma \ref{lem:sharp_v_N}. As $u_N$
		satisfies $u_N\to0$ and $\sqrt N\,a_Nu_N\to1$, by
		\eqref{eq:sharpness-moving-threshold} we have $
		\abs{\G_N^\pi f_{u_N}} \to_P 1$.
	\end{itemize}
	\smallskip \noindent \emph{Finite-dimensional convergence of $\G_N^\pi$.} Fix rational numbers $0<x_1<\cdots<x_d\le1$, and set
	$F_i=(f_{x_1}(Y_i),\ldots,f_{x_d}(Y_i))$. We claim that for all large $N$, $(\xi_i)_{i=1}^N$ consists of independent
	Bernoulli$(1/2)$ variables independent of $(F_i)_{i=1}^N$, i.e., for $\{e_i\}\in \{0,1\}^N$,
	\begin{align}\label{eq:sharpness-fd}
	\Prob\big(\xi_i = e_i, \forall i \in [N]\mid F_{[N]}\big) = 2^{-N}.
	\end{align}
	We first prove $\Prob(S_i=\pm 1\mid F_i) = 1/2$. To this end, we first consider the interval $[0,x_1]$. Note that for large $N$,
	$2u_N<x_1$. On the event $Y_i \in [0,x_1]$, as $S_i= \bm{1}_{Y_i\le u_N} - \bm{1}_{u_N<Y_i\le 2u_N} + R_i \bm{1}_{Y_i>2u_N}$, we may compute 
	\begin{align*}
	\Prob(S_i=1\mid Y_i \leq x_1) = x_1^{-1}[u_N+(x_1-2 u_N)/2] = 1/2.
	\end{align*}
	When $Y_i$ lies in one of the other intervals, $Y_i>x_1>2u_N$, so $S_i=R_i$ and therefore the conditional probability of $S_i=1$ remains $1/2$. This proves $\Prob(S_i=\pm 1\mid F_i) = 1/2$.
	
	As the pairs $(S_i,F_i)$ are independent across $i$ and the entire collection is independent of $(B,U_{[N]})$, for every $s_{[N]} \in \{\pm 1\}^N$,
	\begin{align*}
	\Prob\big(S_i = s_i,\forall i \in [N]\mid F_{[N]}, B, U_{[N]}\big) = \prod_{i \in [N]} \Prob(S_i = s_i\mid F_i) = 2^{-N}. 
	\end{align*}
	Now for $\{e_i\}\in \{0,1\}^N$, as $2\xi_i-1 = BU_iS_i$, for fixed $B, U_{[N]}$ and $i \in [N]$, $\xi_i = e_i$ if and only if $S_i = BU_i(2e_i-1)$. This proves (\ref{eq:sharpness-fd}) upon averaging the conditional probability in the above display over $B, U_{[N]}$.

	Now applying the CLT to $(\xi_i/\pi_i)F_i = 2\xi_iF_i$ gives a centered Gaussian
	limit with covariance $2(x\wedge y)-xy$ at $x,y$ (identifying $f_x$ with $x$), proving (D1). (D2) trivially holds. 
	
	\smallskip \noindent \emph{Asymptotic non-tightness of $\G_N^\pi$.} If $\G_N^\pi$ were asymptotically tight in
	$\ell^\infty(\mathcal F)$, finite-dimensional convergence would give
	$\G_N^\pi\rightsquigarrow H$ for some Gaussian process $H$.
	For $0<\delta<1$, the set $
	C_\delta=\big\{h\in\ell^\infty(\mathcal F):
	\sup_{x\in[0,\delta]\cap \mathbb{Q}}|h(f_x)|\ge 1/2\big\}$
	is closed in the supremum norm. Since $u_N\le\delta$ eventually,
	the portmanteau theorem and the convergence $
	\abs{\G_N^\pi f_{u_N}} \to_P 1$ give
	\begin{align*}
	\Prob(H\in C_\delta)
	\ge \limsup_{N\to\infty}\Prob(\G_N^\pi\in C_\delta)
	\ge \limsup_{N\to\infty}
	\Prob \left(|\G_N^\pi f_{u_N}|\ge 1/2\right)=1.
	\end{align*}
	However, continuity of $H$ at zero and $H(f_0)=0$ imply
	$\Prob(H\in C_\delta)\to0$ as $\delta\downarrow0$, leading to a contradiction.
\end{proof}

\subsection{Proof of (\ref{lem:reject}) in Example \ref{ex:rejective}}\label{subsec:proof_lem:reject}
Fix $Z^{(N)}$. Let $\mathfrak{p}$ be the design under which $v_N$
is computed, and write $
Q=\bigotimes_{i=1}^N\operatorname{Ber}(p_i)$, 
$S=\sum_{i=1}^N\xi_i$, 
$n=\sum_{i=1}^N p_i$ and $
\mathfrak{r}=Q(\,\cdot\mid S=n)$. Recall $\pi_i=\E_{\mathfrak{p}}\xi_i$. For a set $A\subseteq U_N$,
we use the subscript $A$ to denote the marginal law of $\xi_A$. For instance, $Q_A(x) = Q(\xi_A = x)$, $\mathfrak{p}_A(x) = \mathfrak{p}(\xi_A=x)$ and $\mathfrak{r}_A(x) = Q(\xi_A = x\mid S=n)$.

Clearly, we only need to work with the case
$D(\mathfrak{p}\|\mathfrak{r})<\infty$. Then $\mathfrak{p}\ll \mathfrak{r}\ll Q$.

\smallskip\noindent
\emph{Step 1.}\quad Let $\sigma$ be a uniform permutation of $U_N$
and let $K\sim\operatorname{Bin}(N,3/4)$, with the two independent of each other
and of the design. Set $A_0=\varnothing$,
$A_j=\{\sigma(1),\ldots,\sigma(j)\}$, and $A=A_K$. We shall prove that
\begin{equation}\label{eq:rejective-prefix-bound}
Nv_N^2\le 2\E_A D(\mathfrak{p}_A\|Q_A).
\end{equation}

The main ingredient in the proof of (\ref{eq:rejective-prefix-bound}) is the following increment estimate.
\begin{lemma}\label{lem:one-indicator-34}
	Fix $A\subseteq U_N$ and $i\notin A$. Let
	$q_{i,A}=\E_{\mathfrak{p}}[\xi_i\mid\xi_A]$ and
	$\pi_i=\E_{\mathfrak{p}}\xi_i$. Then
	\begin{align*}
	D(\mathfrak{p}_{A\cup\{i\}}\|Q_{A\cup\{i\}})
	-D(\mathfrak{p}_A\|Q_A)
	\ge 2\,\E_{\mathfrak{p}}(q_{i,A}-\pi_i)^2.
	\end{align*}
\end{lemma}
\begin{proof}
	Given $\xi_A$, the conditional law of $\xi_i$ is
	$\operatorname{Ber}(q_{i,A})$ under $\mathfrak{p}$ and
	$\operatorname{Ber}(p_i)$ under $Q$. The chain rule for relative
	entropy therefore gives $
	D(\mathfrak{p}_{A\cup\{i\}}\|Q_{A\cup\{i\}})
	=D(\mathfrak{p}_A\|Q_A)+\E_{\mathfrak{p}}d(q_{i,A},p_i)$, 
	where $d(x,y)=D(\operatorname{Ber}(x)\|\operatorname{Ber}(y))$.
	By the scalar inequality $d(x,y)\ge 2(x-y)^2$ and
	$\E_{\mathfrak{p}}q_{i,A}=\pi_i$,
	\begin{align*}
	\E_{\mathfrak{p}}d(q_{i,A},p_i)
	\ge 2\,\E_{\mathfrak{p}}(q_{i,A}-p_i)^2
	=2\,\E_{\mathfrak{p}}(q_{i,A}-\pi_i)^2+2(\pi_i-p_i)^2,
	\end{align*}
	as desired. 
\end{proof}

First fix a deterministic $0\le k\le N$. For each fixed $\sigma$,
we apply Lemma~\ref{lem:one-indicator-34} with $A=A_{j-1}$ and
$i=\sigma(j)$, and sum over $1\le j\le k$, which gives $
D(\mathfrak{p}_{A_k}\|Q_{A_k})
\ge 2\sum_{j=1}^k \E_{\mathfrak{p}}
(q_{\sigma(j),A_{j-1}}-\pi_{\sigma(j)})^2$. 
The set $A_{j-1}$ is uniform among sets of
size $j-1$, and, conditional on $A_{j-1}$, the label $\sigma(j)$
is uniform on its complement. Thus, by the definition of $v_{N,l}^2$ at the beginning of the proof of Proposition \ref{prop:comparison},  $\E_\sigma\E_{\mathfrak{p}}
(q_{\sigma(j),A_{j-1}}-\pi_{\sigma(j)})^2=v_{N,j-1}^2$. Further using the monotonicity in Lemma~2.1, we have
\begin{align*}
\E_\sigma D(\mathfrak{p}_{A_k}\|Q_{A_k})
\ge 2\sum_{j=1}^k v_{N,j-1}^2
\ge 2(k-m)_+v_N^2.
\end{align*}
Now \eqref{eq:rejective-prefix-bound} follows by taking the expectation over $K$ and noting that $\E (K-m)_+\geq N/4$.

\smallskip\noindent
\emph{Step 2.}\quad Fix $A$. Let $B=A^c$, $w_i=p_i(1-p_i)$,
$w=\sum_i w_i$, and $w_B=\sum_{i\in B}w_i$. In this step
we shall prove that there is a universal constant $c_0>0$ such that, for every $x$ with $Q_A(x)>0$,
\begin{equation}\label{eq:rejective-density-bound}
\frac{\mathfrak r_A(x)}{Q_A(x)}
\le c_0\left(\frac{1+w}{1+w_B}\right)^{1/2}.
\end{equation}
Since $\mathfrak r=Q(\,\cdot\mid S=n)$ and $S_B=\sum_{i\in B}\xi_i$ is independent
of $\xi_A$ under $Q$, we have
\begin{equation}\label{eq:rejective-marginal-ratio}
\frac{\mathfrak r_A(x)}{Q_A(x)}
=\frac{Q(S=n\mid \xi_A=x)}{Q(S=n)}
=\frac{Q(S_B=n-\sum_{i\in A}x_i)}{Q(S=n)} .
\end{equation}
For the denominator, $S$ has integer mean $n$, variance $w$,
and log-concave masses by Lemma~\ref{lem:35-log-concavity}.
Lemma~\ref{lem:35-mass-at-mean} therefore gives
$Q(S=n)\ge c(1+w)^{-1/2}$. For the numerator, $S_B$ is a sum of independent Bernoulli variables
with variance $w_B$. Then Lemma~\ref{lem:35-maximal-mass} gives
$Q(S_B=k)\le C(1+w_B)^{-1/2}$ for every integer $k$.
This proves \eqref{eq:rejective-density-bound}.

\smallskip\noindent
\emph{Step 3. } We will provide a bound for $\E_A D(\mathfrak{p}_A\|Q_A)$ in this step. First, by splitting the logarithm in the relative entropy, we have 
\begin{align}\label{eq:rejective-step3-1}
D(\mathfrak{p}_A\|Q_A)
&=D(\mathfrak{p}_A\|\mathfrak{r}_A)
+\sum_{x:\mathfrak{p}_A(x)>0} \mathfrak{p}_A(x)\log\frac{\mathfrak{r}_A(x)}{Q_A(x)}\stackrel{(\ast)}{\leq} D(\mathfrak{p}\|\mathfrak{r})+C+\frac{1}{2} \log\frac{1+w}{1+w_B}.
\end{align}
In $(\ast)$, we used (i) 
\begin{align*}
D(\mathfrak{p}\|\mathfrak{r}) - D(\mathfrak{p}_A\|\mathfrak{r}_A)
= \sum_{x:\,\mathfrak{p}_A(x)>0} \mathfrak{p}_A(x)\,
D\!\left(
\mathfrak{p}(\xi_B\in\cdot\mid\xi_A=x)
\,\middle\|\,
\mathfrak{r}(\xi_B\in\cdot\mid\xi_A=x)
\right)
\geq 0
\end{align*}
for the first term, and (ii) the estimate (\ref{eq:rejective-density-bound}) for the second term. 

Next, in order to get a bound for $\E_A\log\frac{1+w}{1+w_B}$, we  note that the indicators $(\mathbf 1_{\{i\in B\}})_{i=1}^N$ are independent $\mathrm{Bern}(1/4)$ variables.\footnote{This can be seen by computing $\Prob(A=a)={\Prob(K=|a|)}/{\binom{N}{|a|}}
	=(3/4)^{|a|}(1/4)^{N-|a|}$ and then taking complements, which gives $\Prob_A(B=b)=\prod_{i \in b}(1/4)\prod_{i \notin b}(3/4)$ for $b\subset U_N$.} As $0\le w_i = p_i(1-p_i)\le 1/4$, we have $
\E_Aw_B=w/4$ and $
\var_A(w_B)=\sum_{i=1}^N w_i^2 \var_A (\bm{1}_{i \in B})\leq \frac{3}{16}\sum_iw_i^2\le \frac{w}{16}$. Consequently, Chebyshev's inequality yields
\begin{align}\label{eq:rejective-step3-2}
\E_A\log\frac{1+w}{1+w_B}
\le \log 8+\log(1+w)\,\Prob_A(w_B<w/8)
\le \log 8+4.
\end{align}
Combining (\ref{eq:rejective-step3-1}) and (\ref{eq:rejective-step3-2}), we arrive at $\E_A D(\mathfrak{p}_A\|Q_A)
\le D(\mathfrak{p}\|\mathfrak{r})+C$, which gives the desired estimate in view of (\ref{eq:rejective-prefix-bound}). \qed

\subsection{Verification of Example~\ref{ex:stratified}}\label{subsec:proof_ex:stratified}
We will provide a bound for $v_N^2$ in two steps.

\smallskip\noindent
\emph{Step 1. } In this step, we shall prove that $N v_N^{(\ell),2}\leq 1/2$ for any fixed stratum $\ell$. Let $N_\ell=\abs{U_N(\ell)}$ and $p_\ell=n_\ell/N_\ell$.
If $N_\ell=1$, $v_N^{(\ell),2}=0$ holds trivially.

Suppose $N_\ell \ge2$. Fix $J=A$ with $|A|=m=\floor{N/2}$, and let
\begin{align*}
r_\ell=|A\cap U_N(\ell)|,\qquad T_\ell=\sum_{j\in A\cap U_N(\ell)}\xi_j^{(\ell)},\qquad
q_{i,A}^{(\ell)}
=\E_d[\xi_i^{(\ell)}\mid\xi_A^{(\ell)}]\quad(i\notin A).
\end{align*}
Given $\xi_A^{(\ell)}$, the sampled units in $U_N(\ell)\setminus A$ form a uniform $(n_\ell-T_\ell)$-subset of its $N_\ell-r_\ell$ labels. So for each $i\in U_N(\ell)\setminus A$, we have $
q_{i,A}^{(\ell)}-p_\ell
=\frac{n_\ell-T_\ell}{N_\ell-r_\ell}-p_\ell=\frac{r_\ell p_\ell -T_\ell}{N_\ell-r_\ell}$. Moreover, for fixed $A$, $T_\ell$ is hypergeometric with mean $r_\ell p_\ell$ and variance
$r_\ell p_\ell(1-p_\ell)(N_\ell-r_\ell)/(N_\ell-1)$, so for each $i\in U_N(\ell)\setminus A$, we have 
\begin{align*}
\E_d (q_{i,A}^{(\ell)}-p_\ell)^2
=\frac{r_\ell p_\ell (1-p_\ell)}{(N_\ell-1)(N_\ell-r_\ell)}.
\end{align*}
Given $J=A$, the target $I$ is uniform among the $N-m$ labels
outside $A$, and exactly $N_\ell-r_\ell$ of these labels belong to $U_N(\ell)$. Consequently, using the above display, we obtain
\begin{align*}
\frac{1}{N-m}\sum_{i\notin A}
\E_d(q_{i,A}^{(\ell)}-\pi_i^{(\ell)})^2
&= \frac{1}{N-m}\sum_{i\in U_N(\ell) \setminus A}
\E_d(q_{i,A}^{(\ell)}-\pi_i^{(\ell)})^2  =  \frac{ p_\ell(1-p_\ell)}{(N-m)(N_\ell-1)}\cdot r_\ell \bm{1}_{r_\ell<N_\ell}.
\end{align*}
Finally, we shall average the above display over $J=A$.
As
$\E_A r_\ell=\sum_{j\in U_N(\ell)}\Prob(j\in A)=N_\ell m/N$,
\begin{align*}
N v_N^{(\ell),2}
=\frac{N p_\ell(1-p_\ell)}{(N-m)(N_\ell-1)}
\E_A r_\ell\bm{1}_{r_\ell<N_\ell}
\le \frac{m}{N-m}\frac{N_\ell}{N_\ell-1}p_\ell(1-p_\ell)
\le \frac{1}{2}.
\end{align*}
The last inequality uses $m\le N-m$, $N_\ell/(N_\ell-1)\le2$, and
$p_\ell(1-p_\ell)\le1/4$.

\smallskip\noindent
\emph{Step 2. } In this step, we shall show that $v_N^2=\sum_{\ell=1}^k v_N^{(\ell),2}$. To this end, fix $J=A$ and $i\notin A$, and let $U_N(\ell)$ contain $i$.
The pair $(\xi_i,\xi_{A\cap U_N(\ell)})$ is independent of
$\xi_{A\setminus U_N(\ell)}$ under the design law. Therefore $
q_{i,A}=\E_d[\xi_i\mid\xi_A]
=\E_d[\xi_i\mid\xi_{A\cap U_N(\ell)}]
=q_{i,A}^{(\ell)}$ and  $\pi_i=\pi_i^{(\ell)}$. 
For every $h\ne\ell$, $q_{i,A}^{(h)}=\pi_i^{(h)}=0$.
It then follows for each $i\notin A$ that $
(q_{i,A}-\pi_i)^2
=\sum_{\ell=1}^k(q_{i,A}^{(\ell)}-\pi_i^{(\ell)})^2$. 
Taking the design expectation and averaging over $(I,J)$ as in
(\ref{eq:vn}) gives $v_N^2=\sum_{\ell=1}^k v_N^{(\ell),2}$.

\appendix

\section{Some useful properties of Bernoulli sums}

This appendix collects some properties of Bernoulli sums used in the proof of (\ref{lem:reject}).

\begin{lemma}\label{lem:35-log-concavity}
	Let $T$ be a sum of finitely many independent Bernoulli variables.
	Then its masses $u_j=\Prob(T=j)$ are positive on an integer interval
	and satisfy $u_j^2\ge u_{j-1}u_{j+1}$ for every $j\in \mathbb{Z}$.
\end{lemma}
\begin{proof}
	We write $T=\sum_{\ell =1}^N X_\ell$. Let $T_0=0$, and let
	$T_k=\sum_{\ell=1}^k X_\ell$ for $1\le k\le N$.
	
	We shall prove by induction on $k$ that the positive masses of $T_k$
	form an integer interval and that its masses are log-concave. Clearly, for the base case $k=0$, the masses are $a_j=\mathbf 1_{\{j=0\}}$.
	Their support is $\{0\}$, and $a_j^2\ge a_{j-1}a_{j+1}$
	for every $j\in\mathbb{Z}$. 
	
	We shall now carry out the induction step. 
	
	\smallskip\noindent
	\emph{Step 1. } In this step, we show the support of $T_{k+1}$ is an integer interval. Suppose $a_j=\Prob(T_k=j)$ is positive exactly for
	$L\le j\le U$, and $a_j^2\ge a_{j-1}a_{j+1}$ for every $j$.
	We write $p=\Prob(X_{k+1}=1)$. By independence, we have
	\begin{align*}
	b_j \equiv \Prob(T_{k+1}=j)
	&=\Prob(T_k=j,X_{k+1}=0)
	+\Prob(T_k=j-1,X_{k+1}=1)=(1-p)a_j+pa_{j-1}.
	\end{align*}
	For $0<p<1$, this gives
	\begin{align*}
	b_j>0
	&\iff a_j>0\ \text{or}\ a_{j-1}>0 \iff j\in\{L,\ldots,U\}\cup\{L+1,\ldots,U+1\}
	=\{L,\ldots,U+1\}.
	\end{align*}
	For $p=0$, $b_j=a_j$, and for $p=1$, $b_j=a_{j-1}$.
	In any case, the claim holds.
	
	\smallskip\noindent
	\emph{Step 2. } In this step, we prove the log-concavity claim $b_j^2\ge b_{j-1}b_{j+1}$. To this end, using $b_j = (1-p)a_j+pa_{j-1}$, we obtain after some algebra
	\begin{align*}
	b_j^2-b_{j-1}b_{j+1}
	={}&(1-p)^2\bigl(a_j^2-a_{j-1}a_{j+1}\bigr) +p^2\bigl(a_{j-1}^2-a_{j-2}a_j\bigr) +p(1-p)\bigl(a_ja_{j-1}-a_{j-2}a_{j+1}\bigr).
	\end{align*}
	The first two terms are nonnegative by the induction hypothesis
	at indices $j$ and $j-1$, respectively. For the third, we only need to consider the case $a_{j-2}a_{j+1}>0$. Then the interval support of $T_k$ implies
	$a_{j-1}a_j>0$. Multiplying the two inequalities $
	a_{j-1}^2\ge a_{j-2}a_j$ and $a_j^2\ge a_{j-1}a_{j+1}$
	and dividing by $a_{j-1}a_j$ gives $a_ja_{j-1}\geq a_{j-2}a_{j+1}$. This shows that the third term is also nonnegative, and therefore $b_j^2-b_{j-1}b_{j+1}\ge0$ for every $j$, completing
	the induction.
\end{proof}

\begin{lemma}\label{lem:35-mass-at-mean}
	Let $T$ have log-concave masses $\{u_j\}$ supported on a finite
	integer interval. If
	$\E T=n\in\mathbb{Z}$ and $\operatorname{Var}(T)=v$, then $
	\Prob(T=n)\ge 1/\sqrt{2\pi e(v+1/12)}$.
\end{lemma}
\begin{proof}
	As the linear interpolation $g$ of $j\mapsto\log u_j$ is concave on the
	support and $n$ is an integer, Jensen's inequality gives 
	\begin{align*}
	\log \Prob(T=n)= \log u_n=g(\E T)\ge\E g(T)
	=\sum_{j:u_j>0}u_j\log u_j.
	\end{align*}
	We shall bound from below the RHS $\sum_{j:u_j>0}u_j\log u_j$ via $v$ in the following two steps.
	
	\smallskip\noindent
	\emph{Step 1. } Let $V$ be uniform on $[-1/2,1/2]$ and independent of $T$, and let $f$ be the density of $T+V$. Then, with $I_j \equiv [j-1/2,j+1/2)$, $f(x) = \sum_j \Prob(T=j)\bm{1}_{I_j}(x)=\sum_j u_j\bm{1}_{I_j}(x)$, and therefore
	\begin{align*}
	\int f(x)\log f(x)\,\d{x} = \sum_{j:u_j>0}\int_{I_j} u_j\log u_j\,\d{x} = \sum_{j:u_j>0}u_j\log u_j.
	\end{align*}
	
	\smallskip\noindent
	\emph{Step 2. } We shall now provide a lower bound on $\int f\log f$. Let $s^2=v+1/12$, and let $\phi$
	be the density of $\mathcal{N}(n,s^2)$. Since $D(f\|\phi)=\int f\log f-\int f\log \phi\ge0$,
	\begin{align*}
	\int f\log f\ge\int f\log\phi
	=-\frac{1}{2}\log(2\pi s^2)-\frac{\E[(T+V-n)^2]}{2s^2}
	=-\frac{1}{2}\log(2\pi e s^2).
	\end{align*}
	Combining the three displays gives the bound.
\end{proof}

\begin{lemma}\label{lem:35-maximal-mass}
	Let $T$ be a sum of finitely many independent Bernoulli variables with
	variance $v$. Then there exists a universal constant $c_0>0$ such that $
	\sup_{k\in\mathbb{Z}}\Prob(T=k)\le c_0/\sqrt{1+v}$. 
\end{lemma}
\begin{proof}
	Write $T=\sum_{j=1}^N X_j$, where the $X_j$ are independent and
	$X_j\sim\operatorname{Ber}(p_j)$. Then
	$v=\operatorname{Var}(T)=\sum_{j=1}^N p_j(1-p_j)$, and we may bound the characteristic function of $T$ as follows
	\begin{align}\label{eq:35-maximal-mass_1}
	|\E e^{itT}|
	&=\prod_{j=1}^N|\E e^{itX_j}| \stackrel{(\ast)}{\leq} e^{-2\sin^2(t/2)\sum_{j=1}^N p_j(1-p_j)}
	=e^{-2v\sin^2(t/2)}.
	\end{align}
	In $(\ast)$, we used the following calculation: for $X\sim\operatorname{Ber}(p)$, we have
	$\E e^{itX}=1-p+pe^{it}$, and 
	\begin{align*}
	\abs{\E e^{itX}}^2 &= \abs{1-p+pe^{it}}^2
	=(1-p)^2+p^2+2p(1-p)\cos t \\
	&=1-2p(1-p)(1-\cos t)=1-4p(1-p)\sin^2(t/2)\leq e^{-4p(1-p)\sin^2(t/2)},
	\end{align*}
	where the last inequality follows from $1-z\le e^{-z}$ for $z \in [0,1]$.
	
	On the other hand, for integers $r,k$, the identity $
	\frac{1}{2\pi}\int_{-\pi}^{\pi}e^{it(r-k)}\,\d t
	=\mathbf 1_{\{r=k\}}$ gives
	\begin{align*}
	\Prob(T=k)
	=\frac{1}{2\pi}\int_{-\pi}^{\pi}e^{-ikt}\E e^{itT}\,\d t
	\le\frac{1}{2\pi}\int_{-\pi}^{\pi}|\E e^{itT}|\,\d t \stackrel{(\ast\ast)}{\leq} \frac{1}{2\pi}\int_{-\pi}^{\pi}e^{-2vt^2/\pi^2}\,\d t.
	\end{align*}
	In $(\ast\ast)$, we used both (\ref{eq:35-maximal-mass_1}) and the fact that
	$\sin(|t|/2)\ge |t|/\pi$ for $|t|\le\pi$. The RHS of the above display can be further bounded by $
	\frac{1}{2\pi}\int_{\R}e^{-2vt^2/\pi^2}\,\d t
	=\frac{1}{2\pi}\frac{\pi}{\sqrt{2v}}
	\int_{\R}e^{-s^2}\,\d s
	=\sqrt{{\pi}/{8v}}$. The case where $v$ is near 0 is trivial. 
\end{proof}

\bibliographystyle{alpha}
\bibliography{mybib}

\end{document}